\documentclass{birkjour}
\usepackage{amssymb}
 \newtheorem{thm}{Theorem}[section]
 \newtheorem{cor}[thm]{Corollary}
 \newtheorem{lem}[thm]{Lemma}
 
 \theoremstyle{definition}
 
 \theoremstyle{remark}
 
 \newtheorem*{rem*}{Remark}
 
 \numberwithin{equation}{section}

 \makeatletter
 \renewcommand\ref[1]{{\rm\expandafter\@setref\csname r@#1\endcsname\@firstoffive{#1}}}
 \renewcommand\pageref[1]{{\rm\expandafter\@setref\csname r@#1\endcsname\@secondoffive{#1}}}
 \makeatother

\begin{document}

%
%
%
%
%
%
%
%
%

\title
 {The 2-local derivations of C$^{\ast}$-algebras and group algebras}

\author{Wenbo Huang}
\address{School of Mathematics and Physics, Jiangsu University of Technology, Changzhou,
Jiangsu 213001, P.R. China}
\email{huangwenbo2015@126.com}

\author{Jiankui Li}
\address{School of Mathematics, East China University of Science and Technology, Shanghai
200237, P.R. China}
\email{jkli@ecust.edu.cn}

\author{Shan Li}
\address{School of Mathematics and Physics, Jiangsu University of Technology, Changzhou,
Jiangsu 213001, P.R. China}
\email{lishan\_math@163.com}





\begin{abstract}

In this paper, we prove that every 2-local derivation on any C$^{\ast}$-algebra or group
algebra is a derivation.
\end{abstract}

\maketitle
\section{Introduction}

Recall that a map $\Delta:\mathcal{A}\to\mathcal{A}$ on an algebra $\mathcal{A}$ is called a
2-local derivation if, for every $x,y\in\mathcal{A}$, there exists a derivation
$D_{x,y}:\mathcal{A}\to\mathcal{A}$ such that
\[
\Delta(x)=D_{x,y}(x),\qquad \Delta(y)=D_{x,y}(y).
\]
Here the implementing derivation may depend on the chosen pair $(x,y)$, and no linearity or
continuity is assumed for $\Delta$.

Since every derivation is linear, a 2-local derivation is automatically homogeneous. However,
this does not directly imply additivity. For semiprime complex Banach algebras, once additivity
is established, the map becomes a Jordan derivation, and hence a derivation by Bre\v{s}ar's
theorem \cite{bre}. Thus, recovering additivity from the local realizations associated with
different pairs of elements is the central difficulty in the 2-local derivation problem.

\v{S}emrl \cite{Se} initiated the study of 2-local derivations on operator algebras and proved
that every 2-local derivation on $B(\mathcal{H})$, where $\mathcal{H}$ is an
infinite-dimensional separable Hilbert space, is a derivation. This result was subsequently
extended to arbitrary von Neumann algebras by Ayupov and Arzikulov \cite{aa} and Ayupov and
Kudaybergenov \cite{Ay2}.

Techniques for studying 2-local maps, introduced by Moln\'ar \cite{mol} and Kim and Kim
\cite{kim} on finite-dimensional von Neumann algebras, were subsequently widely applied to the
study of 2-local derivations on matrix algebras, and abundant results were obtained (for more
details we refer to \cite{AKA1,ak16,aka17,he,hlq}). More precisely, for a commutative algebra
$\mathcal{A}$ and $n\ge 2$, every 2-local derivation on the matrix algebra $M_n(\mathcal{A})$ is
a derivation \cite{hlq}; for a non-commutative Banach algebra $\mathcal{A}$ and $n\ge 3$, every
2-local derivation on $M_n(\mathcal{A})$ is again a derivation \cite{aka17}. It is worth
mentioning that, since the corresponding 2-local derivations can be extended and then restricted,
the above results do not require $\mathcal{A}$ to be unital.

However, the derivation property does not hold for 2-local derivations on arbitrary algebras.
Two interesting counterexamples illustrate this phenomenon. First, let $\mathcal{M}$ be a
commutative von Neumann algebra and let $S(\mathcal{M})$ denote the algebra of all measurable
operators affiliated with $\mathcal{M}$. Ayupov, Kudaybergenov and Alauadinov \cite{AKA1}
proved that $S(\mathcal{M})$ admits a 2-local derivation which is not a derivation if and only
if the projection lattice of $\mathcal{M}$ is non-atomic. 
Second, Huang and Li \cite{hl25}
studied the algebra of $2\times2$ upper triangular matrices over a field $F$.
They gave a complete description of its 2-local derivations, showing that their linear space
decomposes as the direct sum of the space of ordinary derivations and an additional component
isomorphic to the space of functions $f:F\to F$ satisfying $f(0)=0$. In particular, this
provides 2-local derivations which are not derivations. 

On the other hand, non-self-adjointness
alone does not lead to such counterexamples: Huang and Li \cite{huang1} proved the derivation
property for semisimple Banach algebras with minimal left ideals whose socle is an essential
ideal. The algebras covered by this result include strongly double triangle subspace lattice
algebras and $\mathcal{J}$-subspace lattice algebras.

These results indicate that the validity of the 2-local derivation problem depends
substantially on the underlying algebraic structure. This leads naturally to the question of
whether every 2-local derivation on an arbitrary C$^{\ast}$-algebra is a derivation
\cite[Open problem 6.25]{akp}. Unlike von
Neumann algebras, a general C$^{\ast}$-algebra need not have a sufficiently rich projection
structure, minimal ideals or a suitable matrix decomposition. Although every C$^{\ast}$-algebra
$\mathcal{A}$ is contained in its bidual von Neumann algebra $\mathcal{A}^{\ast\ast}$, this
inclusion does not directly resolve the problem, since a 2-local derivation is not assumed to
be continuous and therefore cannot be extended to $\mathcal{A}^{\ast\ast}$ in general.

Important progress on this question was made by Huang and Li \cite{hl24}. They proved that
every 2-local derivation on several important classes of C$^{\ast}$-algebras, including
properly infinite, type I and residually finite-dimensional C$^{\ast}$-algebras, is a
derivation. More importantly, they established that the problem for arbitrary
C$^{\ast}$-algebras is equivalent to the corresponding problem for unital primitive antiliminal
C$^{\ast}$-algebras which are not properly infinite (Theorem~3.9 of \cite{hl24}). This
reduction identifies a particularly challenging class for the general problem.

The main result of this paper is a general theorem for Banach $^{\ast}$-algebras admitting a
faithful continuous $^{\ast}$-representation on a Hilbert space. We consider maps whose values
at any two elements can be simultaneously implemented by commutators with an operator in the
ambient $B(\mathcal{H})$; here $[a,z]=az-za$ denotes the commutator. More precisely, we prove the following.

\medskip
\noindent\textbf{Theorem~\ref{thm:2local}.}\ Let $\mathcal{B}$ be a Banach $^{\ast}$-algebra
whose involution is continuous with respect to its Banach algebra norm. Suppose that
$\mathcal{B}$ is continuously embedded as a $^{\ast}$-subalgebra of $B(\mathcal{H})$ for some
Hilbert space $\mathcal{H}$. Let $\Gamma:\mathcal{B}\to\mathcal{B}$ be a map such that, for
every $a,b\in\mathcal{B}$, there exists $z_{a,b}\in B(\mathcal{H})$ satisfying
\[
\Gamma(a)=[a,z_{a,b}],\qquad \Gamma(b)=[b,z_{a,b}].
\]
Then $\Gamma$ is a derivation on $\mathcal{B}$.
\medskip

The proof is based on convex analysis and the geometry of states. By considering self-adjoint
elements with unique maximizing states and passing to their GNS representations, we construct a
linear scalar-valued functional that controls the local spatial realizations. This enables us to
establish additivity without assuming any linearity or continuity of the original map. The
derivation property then follows from the semiprimeness of $\mathcal{B}$ and Bre\v{s}ar's
theorem \cite{bre}.

We apply Theorem~\ref{thm:2local} to two important settings. First, using Losert's description
of derivations on group algebras \cite{los} and the left regular representation, we obtain that
every 2-local derivation on the group algebra $L^{1}(\mathcal{G})$ of an arbitrary locally compact group
$\mathcal{G}$ is a derivation. Second, combining Theorem~\ref{thm:2local} with the reduction theorem of
Huang and Li \cite[Theorem 3.9]{hl24}, we obtain the corresponding result for arbitrary
C$^{\ast}$-algebras.
\section{Main results}\label{sec:main}

\begin{thm}\label{thm:2local}
Let $(\mathcal{B},\|\cdot\|_{\mathcal{B}})$ be a Banach $*$-algebra whose involution
is continuous with respect to the Banach algebra norm. Suppose that $\mathcal{B}$
is continuously embedded into $B(\mathcal{H})$ and regarded as a $*$-subalgebra of it,
i.e., there exists a constant $C>0$ such that for every $b\in\mathcal{B}$,
\[
\|b\|_{\mathrm{op}}\le C\|b\|_{\mathcal{B}}.
\]
Let $\Gamma:\mathcal{B}\to\mathcal{B}$ be a map satisfying: for any $a,b\in\mathcal{B}$
there exists $z_{a,b}\in B(\mathcal{H})$ such that
\[
\Gamma(a)=[a,z_{a,b}],\qquad \Gamma(b)=[b,z_{a,b}].
\]
Then $\Gamma$ is a derivation on $\mathcal{B}$.
\end{thm}

\begin{rem*}
This theorem does not require that $\mathcal{B}$ be unital, nor that
$\mathcal{B}$ be complete with respect to the operator norm; moreover,
no linearity, continuity or boundedness is required of the map $\Gamma$.
\end{rem*}

\begin{lem}\label{lem:dense-states}
Let $(\mathcal{D},\|\cdot\|_{\mathcal{D}})$ be a separable Banach $*$-algebra which
can be continuously embedded into $B(\mathcal{H})$, that is, there exists a constant
$C>0$ such that for every $b\in\mathcal{D}$,
\[
\|b\|_{\mathrm{op}}\le C\|b\|_{\mathcal{D}}.
\]
Set
\[
\mathcal{A}_0=\overline{\mathcal{D}+\mathbb{C}I}^{\ \|\cdot\|_{\mathrm{op}}}
\subseteq B(\mathcal{H}),
\]
and denote by $S(\mathcal{A}_0)$ the state space of $\mathcal{A}_0$. Then there
exists a subset $\mathcal{G}$ of $\mathcal{D}_{sa}$ which is dense in
$\mathcal{D}_{sa}$ with respect to $\|\cdot\|_{\mathcal{D}}$, and such that for
every $a\in\mathcal{G}$ there is a unique $\omega_a\in S(\mathcal{A}_0)$ satisfying
\begin{equation}\label{eq:state}
\omega_a(a)=\max_{\omega\in S(\mathcal{A}_0)}\omega(a).
\end{equation}
\end{lem}

\begin{proof}
By the Banach--Alaoglu theorem, the unit ball of $\mathcal{A}_0^{*}$ is
weak$^{*}$-compact, and $S(\mathcal{A}_0)$ is weak$^{*}$-closed, hence
$S(\mathcal{A}_0)$ is weak$^{*}$-compact. For every $a\in(\mathcal{A}_0)_{sa}$ the
function $\omega\mapsto\omega(a)$ is weak$^{*}$-continuous and real-valued, so it
attains its maximum on the non-empty compact set $S(\mathcal{A}_0)$, that is, for
every $a\in(\mathcal{A}_0)_{sa}$ there exists $\omega_a\in S(\mathcal{A}_0)$
satisfying \eqref{eq:state}.

On the separable real Banach space $\mathcal{D}_{sa}$ define
\begin{equation}\label{eq:F}
F:\mathcal{D}_{sa}\to\mathbb{R},\qquad
F(a)=\max_{\omega\in S(\mathcal{A}_0)}\omega(a).
\end{equation}
For $a,b\in\mathcal{D}_{sa}$ and $t\in[0,1]$ we have
\[
F\big(ta+(1-t)b\big)
=\max_{\omega\in S(\mathcal{A}_0)}\big(t\,\omega(a)+(1-t)\,\omega(b)\big)
\le tF(a)+(1-t)F(b),
\]
so $F$ is convex. On the other hand,
\[
|F(a)-F(b)|\le\sup_{\omega\in S(\mathcal{A}_0)}|\omega(a-b)|
\le\|a-b\|_{\mathrm{op}}\le C\|a-b\|_{\mathcal{D}},
\]
so $F$ is Lipschitz with respect to the Banach norm of $\mathcal{D}$. By Mazur's
theorem on G\^ateaux differentiability there is a $G_\delta$ set
$\mathcal{G}\subseteq\mathcal{D}_{sa}$ such that $F$ is G\^ateaux
differentiable at every point of $\mathcal{G}$.

Next, we show that for every $a\in\mathcal{G}$ the state satisfying \eqref{eq:state}
is unique.

 Fix $a\in\mathcal{G}$ and let $\omega$ be a maximizing state of $a$,
i.e.\ $\omega(a)=F(a)$. For $b\in\mathcal{D}_{sa}$ and $t\in\mathbb{R}$ we have
\[
F(a+tb)\ge\omega(a+tb)=F(a)+t\,\omega(b).
\]
For $t>0$ this yields
\[
\frac{F(a+tb)-F(a)}{t}\ge\omega(b),
\]
and letting $t\to0^{+}$ we obtain $F'(a)(b)\ge\omega(b)$. For $t<0$ the same
computation yields
\[
\frac{F(a+tb)-F(a)}{t}\le\omega(b),
\]
and letting $t\to0^{-}$ we obtain $F'(a)(b)\le\omega(b)$. Since the left and
right directional derivatives coincide,
\begin{equation}\label{eq:deriv}
\omega(b)=F'(a)(b),\qquad b\in\mathcal{D}_{sa}.
\end{equation}
If $\omega_1,\omega_2$ are maximizing states of $a$, then \eqref{eq:deriv}
gives $\omega_1=\omega_2$ on $\mathcal{D}_{sa}$, and hence
$\omega_1(d)=\omega_2(d)$ for every $d\in\mathcal{D}$. Since
$\omega_1(I)=\omega_2(I)=1$, the two states coincide on $\mathcal{D}+\mathbb{C}I$.
Finally, $\mathcal{D}+\mathbb{C}I$ is dense in $\mathcal{A}_0$ in the operator
norm and states are continuous with respect to this norm, so
$\omega_1=\omega_2$.
\end{proof}

\begin{lem}\label{lem:nonzero}
Let $\mathcal{D}$ and $\mathcal{A}_0$ satisfy the assumptions of
Lemma~\ref{lem:dense-states}. Then for every non-zero element $h\in\mathcal{D}$
there exists $a\in\mathcal{D}_{sa}$ such that the maximizing state $\omega_a$
of $a$ satisfies
\[
\omega_a(h)\neq 0.
\]
\end{lem}

\begin{proof}
Put $h_1=\dfrac{h+h^{*}}{2}$ and $h_2=\dfrac{h-h^{*}}{2i}$. Since $h\neq0$, the
elements $h_1$ and $h_2$ do not vanish simultaneously. Choose
$d\in\{h_1,-h_1,h_2,-h_2\}$ such that
\[
\|d\|_{\mathrm{op}}=\max\sigma_{\mathcal{A}_0}(d)=r>0 ,
\]
where $\sigma_{\mathcal{A}_0}(\cdot)$ denotes the spectrum in $\mathcal{A}_0$.
By \eqref{eq:F} we have $F(d)=r$. By Lemma~\ref{lem:dense-states}, the elements
possessing a unique maximizing state are dense in $\mathcal{D}_{sa}$ with respect
to $\|\cdot\|_{\mathcal{D}}$; using $\|b\|_{\mathrm{op}}\le C\|b\|_{\mathcal{D}}$
for $b\in\mathcal{D}$, we may choose $a\in\mathcal{D}_{sa}$ such that
$\|a-d\|_{\mathrm{op}}<r/4$. Hence
\begin{align*}
\omega_a(d)&\ge\omega_a(a)-\|a-d\|_{\mathrm{op}}\\
&=F(a)-\|a-d\|_{\mathrm{op}}\\
&\ge F(d)-2\|a-d\|_{\mathrm{op}}\\
&>r-\frac{r}{2}=\frac{r}{2}>0 .
\end{align*}
Since $\omega_a(d)>0$, we conclude that $\omega_a(h)\neq0$.
\end{proof}

\begin{lem}\label{lem:eigenspace}
Let $\mathcal{A}$ be a unital separable C$^{\ast}$-algebra, and let $\omega_a$ be
the unique maximizing state of a non-zero self-adjoint element $a\in\mathcal{A}$.
Let $(\rho,\mathcal{H},\xi)$ be the GNS representation of $\omega_a$ and put
\[
\lambda=\omega_a(a).
\]
Then
\[
E_\lambda=\ker(\rho(a)-\lambda I)=\mathbb{C}\xi.
\]
\end{lem}

\begin{proof}
Since
\[
\lambda=\omega_a(a)=\max_{\omega\in S(\mathcal{A})}\omega(a)=\max\sigma(a),
\]
we have $\omega(\lambda I_{\mathcal{A}}-a)\ge0$ for every $\omega\in S(\mathcal{A})$,
i.e.\ $\lambda I_{\mathcal{A}}-a$ is a positive element of $\mathcal{A}$. Hence
$\rho(\lambda I_{\mathcal{A}}-a)\ge0$, that is,
\[
\lambda I_{\mathcal{K}}-\rho(a)\ge0 .
\]
On the other hand, $\omega_a(\lambda I_{\mathcal{A}}-a)=0$, hence
\[
\big\langle\rho(\lambda I_{\mathcal{A}}-a)\xi,\xi\big\rangle=0,
\]
that is,
\[
0=\big\langle(\lambda I_{\mathcal{K}}-\rho(a))\xi,\xi\big\rangle
=\big\|(\lambda I_{\mathcal{K}}-\rho(a))^{1/2}\xi\big\|^{2},
\]
and therefore $(\lambda I_{\mathcal{K}}-\rho(a))\xi=0$, i.e.\
$\mathbb{C}\xi\subseteq E_\lambda$.

We next show that $\dim E_\lambda=1$. Take a unit vector $\eta\in E_\lambda$ and
define
\[
\omega(b)=\langle\rho(b)\eta,\eta\rangle,\qquad b\in\mathcal{A}.
\]
Clearly $\omega$ is positive and $\omega(I_{\mathcal{A}})=1$, so
$\omega\in S(\mathcal{A})$. Since $\eta\in E_\lambda$ we have
$\rho(a)\eta=\lambda\eta$, hence
\[
\omega(a)=\lambda=\omega_a(a).
\]
By the uniqueness of $\omega_a$ we obtain $\omega=\omega_a$, that is,
\begin{equation}
\langle\rho(b)\eta,\eta\rangle=\omega_a(b)\|\eta\|^{2},
\qquad b\in\mathcal{A},\ \eta\in E_\lambda .
\end{equation}
By the polarization identity,
\begin{equation}\label{eq:polar}
\langle\rho(b)\eta,\zeta\rangle=\omega_a(b)\langle\eta,\zeta\rangle,
\qquad b\in\mathcal{A},\ \eta,\zeta\in E_\lambda .
\end{equation}

Assume that $\dim E_\lambda\ge2$. Since $\xi\in E_\lambda$, there is a non-zero
vector $\zeta\in E_\lambda$ with $\langle\xi,\zeta\rangle=0$. By \eqref{eq:polar},
\[
\langle\rho(b)\xi,\zeta\rangle=0,\qquad b\in\mathcal{A},
\]
so $\zeta$ is orthogonal to $\rho(\mathcal{A})\xi$. Since
$\overline{\rho(\mathcal{A})\xi}=\mathcal{K}$, we get $\zeta=0$, a contradiction.
Hence $\dim E_\lambda=1$.
\end{proof}

Let $\mathcal{A}_0\subseteq B(\mathcal{H})$ be a C$^{\ast}$-subalgebra containing the
unit $I_{\mathcal{H}}$, and let $\omega\in S(\mathcal{A}_0)$. By the Hahn--Banach
theorem, $\omega$ extends to a state $\tilde\omega\in S(B(\mathcal{H}))$. Let
$(\pi,\tilde{\mathcal{K}},\xi)$ be the GNS representation of $\tilde\omega$ and set
\[
\mathcal{K}=\overline{\pi(\mathcal{A}_0)\xi}\subseteq\tilde{\mathcal{K}},
\]
with $P$ the orthogonal projection of $\tilde{\mathcal{K}}$ onto $\mathcal{K}$.
Since $\pi(a)\pi(\mathcal{A}_0)\xi\subseteq\pi(\mathcal{A}_0)\xi$ for
$a\in\mathcal{A}_0$, the subspace $\mathcal{K}$ is invariant under
$\pi(\mathcal{A}_0)$; as $\pi(a^{*})=\pi(a)^{*}$, it is reducing, so $P$ commutes
with $\pi(\mathcal{A}_0)$:
\begin{equation}\label{eq:commute}
\pi(a)P=P\pi(a),\qquad a\in\mathcal{A}_0 .
\end{equation}
Hence $\rho(a):=P\pi(a)P=\pi(a)P$ ($a\in\mathcal{A}_0$) defines a representation of
$\mathcal{A}_0$ on $\mathcal{K}$, and by $P\xi=\xi$ and
$\overline{\pi(\mathcal{A}_0)\xi}=\mathcal{K}$,
\[
\langle\rho(a)\xi,\xi\rangle=\langle\pi(a)\xi,\xi\rangle
=\tilde\omega(a)=\omega(a),
\]
with $\xi$ cyclic; thus $(\rho,\mathcal{K},\xi)$ is a GNS representation of
$\omega$. We shall identify the corner algebra $PB(\tilde{\mathcal{K}})P$ with
$B(\mathcal{K})$, and write $PTP\in B(\mathcal{K})$ for $T\in B(\tilde{\mathcal{K}})$.

\begin{lem}\label{lem:Lambda}
Let $\mathcal{B}$ and $\Gamma$ satisfy the assumptions of Theorem~\ref{thm:2local},
and let $\mathcal{D}\subset\mathcal{B}$ be a Banach $*$-subalgebra. Put
\[
\mathcal{A}_0=\overline{\mathcal{D}+\mathbb{C}I_{\mathcal{H}}}^{\ \|\cdot\|_{\mathrm{op}}}.
\]
Let $\omega\in S(\mathcal{A}_0)$, let $\mathcal{K}$ be the Hilbert space obtained
above, and let $(\rho,\mathcal{K},\xi)$ be the GNS representation of $\omega$.
Define the map
\[
\Lambda:\mathcal{D}\to B(\mathcal{K}),\qquad
\Lambda(b)=P\pi\big(\Gamma(b)\big)P,\quad b\in\mathcal{D}.
\]
Then for any $b,c\in\mathcal{D}$ there exists $Z_{b,c}\in B(\mathcal{K})$ such that
\[
\Lambda(b)=[\rho(b),Z_{b,c}],\qquad \Lambda(c)=[\rho(c),Z_{b,c}],
\]
and if $\Gamma(b)\in\mathcal{D}$, then
\[
\Lambda(b)=\rho\big(\Gamma(b)\big).
\]
\end{lem}

\begin{proof}
By the definition of $\Gamma$, for any $b,c\in\mathcal{D}$ there exists
$z_{b,c}\in B(\mathcal{H})$ such that
\[
\Gamma(b)=[b,z_{b,c}],\qquad \Gamma(c)=[c,z_{b,c}].
\]
Hence, using $P\pi(b)P=\rho(b)$ for $b\in\mathcal{D}$,
\begin{align*}
\Lambda(b)&=P\pi\big(\Gamma(b)\big)P
=P\pi\big(bz_{b,c}-z_{b,c}b\big)P\\
&=\big(P\pi(b)P\big)\big(P\pi(z_{b,c})P\big)
-\big(P\pi(z_{b,c})P\big)\big(P\pi(b)P\big)\\
&=\big[\rho(b),\,P\pi(z_{b,c})P\big].
\end{align*}
Similarly $\Lambda(c)=[\rho(c),P\pi(z_{b,c})P]$. Put
$Z_{b,c}=P\pi(z_{b,c})P\in B(\mathcal{K})$; then
\[
\Lambda(b)=[\rho(b),Z_{b,c}],\qquad \Lambda(c)=[\rho(c),Z_{b,c}].
\]
Finally, if $\Gamma(b)\in\mathcal{D}\subset\mathcal{A}_0$, then
\[
\Lambda(b)=P\pi\big(\Gamma(b)\big)P=\rho\big(\Gamma(b)\big).
\]
The proof is complete.
\end{proof}

\begin{lem}\label{lem:varphi}
Let $\mathcal{D}$, $\rho$ and $\Lambda$ satisfy the assumptions of
Lemma~\ref{lem:Lambda}. If there exist $a\in\mathcal{D}_{sa}$, a unit vector
$\xi\in\mathcal{K}$ and $\lambda\in\mathbb{R}$ such that
\begin{equation}\label{eq:kernel}
\ker\big(\rho(a)-\lambda I_{\mathcal{K}}\big)=\mathbb{C}\xi,
\end{equation}
then
\[
\varphi:\mathcal{D}\to\mathbb{C},\qquad
\varphi(b)=\langle \Lambda(b)\xi,\xi\rangle
\]
is a linear functional on $\mathcal{D}$.
\end{lem}

\begin{proof}
By Lemma~\ref{lem:Lambda}, fix $Z_a\in B(\mathcal{K})$ with
\[
\Lambda(a)=[\rho(a),Z_a].
\]
For $b\in\mathcal{D}$, let $Z_{a,b}$ be a joint realizing element of $a$ and $b$,
that is,
\[
\Lambda(a)=[\rho(a),Z_{a,b}],\qquad \Lambda(b)=[\rho(b),Z_{a,b}].
\]
Put $W_b=Z_{a,b}-Z_a$. Then
\[
[\rho(a),W_b]=0 .
\]
Taking adjoints in $[\rho(a),W_b]=0$ and using that $\rho(a)$ is self-adjoint, we
obtain
\[
[\rho(a),W_b^{*}]=0 .
\]
By \eqref{eq:kernel}, and since $W_b$ and $W_b^{*}$ both commute with $\rho(a)$,
there exist $\alpha_b,\beta_b\in\mathbb{C}$ such that
\[
W_b\xi=\alpha_b\xi,\qquad W_b^{*}\xi=\beta_b\xi .
\]
Then
\[
\alpha_b=\langle W_b\xi,\xi\rangle=\overline{\beta_b},
\]
i.e.\ $\beta_b=\bar\alpha_b$. Hence
\begin{align*}
\big\langle[\rho(b),W_b]\xi,\xi\big\rangle
&=\big\langle\rho(b)W_b\xi,\xi\big\rangle
-\big\langle W_b\rho(b)\xi,\xi\big\rangle\\
&=\alpha_b\big\langle\rho(b)\xi,\xi\big\rangle
-\big\langle\rho(b)\xi,W_b^{*}\xi\big\rangle\\
&=\alpha_b\big\langle\rho(b)\xi,\xi\big\rangle
-\alpha_b\big\langle\rho(b)\xi,\xi\big\rangle=0 .
\end{align*}
Consequently
\begin{align*}
\varphi(b)&=\big\langle\Lambda(b)\xi,\xi\big\rangle\\
&=\big\langle[\rho(b),Z_{a,b}]\xi,\xi\big\rangle\\
&=\big\langle[\rho(b),Z_a+W_b]\xi,\xi\big\rangle\\
&=\big\langle[\rho(b),Z_a]\xi,\xi\big\rangle .
\end{align*}
Since $Z_a$ is fixed and $\rho$ is linear, the map $b\mapsto[\rho(b),Z_a]$ is
linear, and so is $\varphi$.
\end{proof}

\begin{proof}[Proof of Theorem~\ref{thm:2local}]
We first prove that $\Gamma$ is additive. Suppose the contrary. Then there exist
non-zero $x,y\in\mathcal{B}$ such that
\[
h=\Gamma(x+y)-\Gamma(x)-\Gamma(y)\neq0 .
\]
Let $\mathcal{D}$ be the closure, with respect to $\|\cdot\|_{\mathcal{B}}$, of the
$*$-subalgebra generated by $x$, $y$, $\Gamma(x)$, $\Gamma(y)$, $\Gamma(x+y)$ and
their adjoints. Then $\mathcal{D}$ is a separable Banach $*$-subalgebra of
$\mathcal{B}$ containing $h$. Put
\[
\mathcal{A}_0=\overline{\mathcal{D}+\mathbb{C}I_{\mathcal{H}}}^{\ \|\cdot\|_{\mathrm{op}}};
\]
then $\mathcal{A}_0$ is a separable C$^{\ast}$-subalgebra of $B(\mathcal{H})$, and
$I_{\mathcal{H}}$ belongs to $\mathcal{A}_0$. By Lemma~\ref{lem:dense-states}, there exists a
$G_\delta$-subset $\mathcal{G}$ of $\mathcal{D}_{sa}$ such that every element of
$\mathcal{G}$ has a unique maximizing state in $S(\mathcal{A}_0)$. By
Lemma~\ref{lem:nonzero}, there exists $a\in\mathcal{D}_{sa}$ whose unique maximizing
state $\omega_a$ satisfies
\begin{equation}\label{eq:hne0}
\omega_a(h)\neq0 .
\end{equation}

Extend $\omega_a$ to a state $\tilde\omega_a\in S(B(\mathcal{H}))$ and let
$(\pi,\tilde{\mathcal{K}},\xi)$ be the GNS representation of $\tilde\omega_a$. Put
\[
\mathcal{K}=\overline{\pi(\mathcal{A}_0)\xi},
\]
and let $P$ be the orthogonal projection of $\tilde{\mathcal{K}}$ onto
$\mathcal{K}$. As before we identify the corner algebra $PB(\tilde{\mathcal{K}})P$
with $B(\mathcal{K})$, and define
\[
\rho:\mathcal{A}_0\to B(\mathcal{K}),\qquad \rho(a)=P\pi(a)P .
\]
Then $(\rho,\mathcal{K},\xi)$ is a GNS representation of $\omega_a$, whence
\[
\omega_a(h)=\langle\rho(h)\xi,\xi\rangle\neq0 .
\]
Put $\lambda=\omega_a(a)$. By Lemma~\ref{lem:eigenspace},
\begin{equation}\label{eq:ker2}
\ker\big(\rho(a)-\lambda I_{\mathcal{K}}\big)=\mathbb{C}\xi .
\end{equation}

Define the map
\[
\Lambda:\mathcal{D}\to B(\mathcal{K}),\qquad
\Lambda(b)=P\pi\big(\Gamma(b)\big)P,\quad b\in\mathcal{D}.
\]
By Lemma~\ref{lem:Lambda}, for any $b,c\in\mathcal{D}$ there exists
$Z_{b,c}\in B(\mathcal{K})$ such that
\[
\Lambda(b)=[\rho(b),Z_{b,c}],\qquad \Lambda(c)=[\rho(c),Z_{b,c}].
\]
In particular, since $\Gamma(x),\Gamma(y),\Gamma(x+y)\in\mathcal{D}$,
Lemma~\ref{lem:Lambda} gives
\[
\Lambda(x)=\rho\big(\Gamma(x)\big),\quad
\Lambda(y)=\rho\big(\Gamma(y)\big),\quad
\Lambda(x+y)=\rho\big(\Gamma(x+y)\big).
\]
Define
\[
\varphi:\mathcal{D}\to\mathbb{C},\qquad
\varphi(b)=\langle\Lambda(b)\xi,\xi\rangle .
\]
By Lemma~\ref{lem:varphi} the map $\varphi$ is linear. Hence
\begin{align*}
0&=\varphi(x+y)-\varphi(x)-\varphi(y)\\
&=\langle\Lambda(x+y)\xi,\xi\rangle-\langle\Lambda(x)\xi,\xi\rangle
-\langle\Lambda(y)\xi,\xi\rangle\\
&=\langle\rho(\Gamma(x+y))\xi,\xi\rangle-\langle\rho(\Gamma(x))\xi,\xi\rangle
-\langle\rho(\Gamma(y))\xi,\xi\rangle\\
&=\big\langle\rho\big(\Gamma(x+y)-\Gamma(x)-\Gamma(y)\big)\xi,\xi\big\rangle\\
&=\langle\rho(h)\xi,\xi\rangle=\omega_a(h),
\end{align*}
which contradicts \eqref{eq:hne0}. Thus $\Gamma$ is additive.

Next we show that $\Gamma$ is a Jordan derivation. For $x\in\mathcal{B}$ and
$\alpha\in\mathbb{C}$, let $z_{x,\alpha x}$ be a joint realizing element of the
pair $(x,\alpha x)$. Then
\[
\Gamma(\alpha x)=[\alpha x,z_{x,\alpha x}]
=\alpha[x,z_{x,\alpha x}]=\alpha\Gamma(x).
\]
Together with the additivity this shows that $\Gamma$ is linear.

For the pair $(x,x^{2})$, let $z_{x,x^{2}}$ be a joint realizing element. Then
\[
\Gamma\big(x^{2}\big)=\big[x^{2},z_{x,x^{2}}\big]
=x\big[x,z_{x,x^{2}}\big]+\big[x,z_{x,x^{2}}\big]x
=x\Gamma(x)+\Gamma(x)x .
\]
Hence $\Gamma$ is a Jordan derivation.

Finally we prove that $\Gamma$ is a derivation. Suppose that there exists
$b\in\mathcal{B}$ such that $b\mathcal{B}b=\{0\}$. Since $b^{*}\in\mathcal{B}$, we
have
\[
bb^{*}b=0,
\]
and hence
\[
(b^{*}b)^{2}=b^{*}\big(bb^{*}b\big)=0 .
\]
Since $b^{*}b$ is a positive operator on $\mathcal{H}$, we get $b^{*}b=0$, and
therefore $b=0$. Thus $\mathcal{B}$ is a semiprime complex Banach algebra. By
Bre\v{s}ar's theorem \cite{bre}, every Jordan derivation on a semiprime Banach
algebra is a derivation; consequently $\Gamma$ is a derivation.
\end{proof}

\begin{cor}\label{cor:group}
Let $\mathcal{G}$ be a locally compact group. Then every 2-local derivation on the group
algebra $L^{1}(\mathcal{G})$ is a derivation.
\end{cor}

\begin{proof}
Let $\Delta:L^{1}(\mathcal{G})\to L^{1}(\mathcal{G})$ be a 2-local derivation. By Losert's theorem
\cite{los} on derivations of group algebras, for any $f,g\in L^{1}(\mathcal{G})$ there exists
$\mu_{f,g}\in M(\mathcal{G})$, where $M(\mathcal{G})$ is the measure algebra of $\mathcal{G}$ and the
multiplication is convolution, such that
\[
\Delta(f)=[f,\mu_{f,g}],\qquad \Delta(g)=[g,\mu_{f,g}].
\]
Consider the left regular representation $\lambda:L^{1}(\mathcal{G})\to B(L^{2}(\mathcal{G}))$, which
is faithful and extends naturally to a bounded representation of $M(\mathcal{G})$ on
$L^{2}(\mathcal{G})$. Put
\[
\mathcal{B}=\lambda\big(L^{1}(\mathcal{G})\big)
\]
and, for $f\in L^{1}(\mathcal{G})$, set $\|\lambda(f)\|_{\mathcal{B}}=\|f\|_{1}$; then
$\mathcal{B}$ is a Banach $*$-algebra with $\|\lambda(f)\|_{\mathrm{op}}\le\|f\|_{1}$. Define
\[
\Gamma:\mathcal{B}\to\mathcal{B},\qquad
\Gamma\big(\lambda(f)\big)=\lambda\big(\Delta(f)\big).
\]
Then
\[
\Gamma\big(\lambda(f)\big)=\lambda\big([f,\mu_{f,g}]\big)
=\big[\lambda(f),\lambda(\mu_{f,g})\big],
\]
and similarly $\Gamma(\lambda(g))=[\lambda(g),\lambda(\mu_{f,g})]$. Thus $\Gamma$
satisfies the assumptions of Theorem~\ref{thm:2local} with
$z=\lambda(\mu_{f,g})\in B(L^{2}(\mathcal{G}))$, and hence $\Gamma$ is a derivation on
$\mathcal{B}$. Since $\lambda$ is faithful, $\Delta$ is a derivation.
\end{proof}
Combining Theorem~10.6 of \cite{Davidson} and Theorem~3.9 of \cite{hl24} with
Theorem~\ref{thm:2local}, we obtain the following result.

\begin{cor}\label{cor:Cstar}
Let $\mathcal{A}$ be a C$^{\ast}$-algebra. Then every 2-local derivation on
$\mathcal{A}$ is a derivation.
\end{cor}

\medskip
\noindent\textbf{Use of artificial intelligence.}
The mathematical ideas and the overall strategy of the arguments in this paper are due to the
authors. The AI assistant Doubao took part in working out the proof techniques and the details
of the arguments in a few places. Doubao was also
used for the English language editing of the manuscript, for typesetting, and for the
verification of bibliographic data. The authors have checked all the arguments and take full
responsibility for the content of the paper.

\end{document}